\documentclass[12pt]{article}
\usepackage[a4paper,margin=1.25in]{geometry}
\usepackage{amsmath,amssymb,amsthm}
\usepackage[skip=12pt plus 2pt]{parskip}

\IfFileExists{bbm.sty}{\usepackage{bbm}\newcommand{\ind}{\mathbbm{1}}}%
  {\newcommand{\ind}{\mathrm{1\mkern-4.3mu l}}}

\newtheorem{theorem}{Theorem}[section]
\newtheorem{lemma}[theorem]{Lemma}
\newtheorem{corollary}[theorem]{Corollary}

\newcommand{\F}{\mathbb{F}}
\newcommand{\Fbar}{\overline{F}}
\newcommand{\C}{\mathbb{C}}
\newcommand{\Qlbar}{\bar{\mathbb{Q}}_\ell}
\newcommand{\ord}{\operatorname{ord}}
\newcommand{\ch}{\operatorname{char}}

\begin{document}
\baselineskip=16.3pt
\parskip=14pt

\begin{center}
{\Large\bfseries Primitive Polynomials over Finite Fields of the\\[4pt]
form $D_n(x,a)-b$\par}

\vspace{8mm}
{\large Gary McGuire }

\vspace{6mm}
{\large School of Mathematics and Statistics\\
University College Dublin\\
Ireland\par}
\end{center}

\vspace{8mm}
\noindent{\large\bfseries Abstract}

Let $D_n(x,a)$ be the Dickson polynomial of degree $n$. We present a
proof that for every odd $n\ge 3$, and for every nonzero $a\in\F_q$, there exists a primitive polynomial over
$\F_q$ of the form $D_n(x,a)-b$, for all prime powers $q$ sufficiently large with
$q\equiv\pm1\pmod n$.

MSC 11T06

Keywords primitive polynomial, Dickson polynomial

\newpage

\section{Introduction}

Let $n\ge 3$ be an odd integer, let $q$ be a prime power such that $n$ divides
$q-1$ or $q+1$, let $F=\F_q$, and let $L=\F_{q^n}$. An element $\alpha\in L$ is
\emph{primitive} if it is a generator for the cyclic group $L^\times$. A monic
polynomial $f\in F[x]$ of degree $n$ is said to be \emph{primitive} if it is the
minimal polynomial of a primitive element of $L$.

For $a\in F$ the Dickson polynomials $D_k(x,a)\in F[x]$ are defined by
\[
D_0(x,a)=2,\quad D_1(x,a)=x,\quad
D_{k+1}(x,a)=x\,D_k(x,a)-a\,D_{k-1}(x,a)\ \ (k\ge 1).
\]
For $k\ge1$ the polynomial $D_k(x,a)$ is monic of degree $k$. For example
$D_3(x,a)=x^3-3ax$ and $D_5(x,a)=x^5-5ax^3+5a^2x$.

In this article we will prove the following theorem.

\begin{theorem}\label{thm:main}
Let $n\ge 3$ be an odd integer. There exists $q_0=q_0(n)$ such that for any prime power
$q\ge q_0$ with $n\mid (q-1)$ or $n\mid (q+1)$, and any nonzero $a\in\F_q$, there
exists $b\in\F_q$ such that $D_n(x,a)-b$ is a primitive polynomial in $\F_q[x]$.
\end{theorem}

For example, every prime power $q$ not divisible by $3$ satisfies
$q\equiv\pm1\pmod 3$, and $D_3(x,a)-b=x^3-3ax-b$. So the case $n=3$ of
Theorem~\ref{thm:main} says that for all sufficiently large $q$ not divisible by
$3$, and every nonzero $c\in\F_q$, there exists $d\in\F_q$ such that $x^3+cx+d$ is
a primitive polynomial in $\F_q[x]$.

Computer experiments indicate that Theorem~\ref{thm:main} holds for all $q>61$
when $n=3$, for all $q>9$ when $n=5$, and for all $q>41$ when $n=7$, however we do
not attempt to prove this in this article.

The assumption that $n$ is odd is necessary. If $n$ is even and $q$ is odd then
$D_n(-x,a)=D_n(x,a)$, so the roots of $D_n(x,a)-b$ come in pairs $\pm y$, and such
a polynomial is never primitive. If $n$ is even and $q$ is even then
$D_n(x,a)=D_{n/2}(x,a)^2$, so $D_n(x,a)-b$ is a square. The irreducibility of the
polynomials $D_n(x,a)+b$ was studied by Gao and Mullen \cite{GM}.

In section 2 we prove some background results that we will need. Section 2.3
constructs a rational function $P(x)$ which is the key to our proof. Section 3
proves a character sum bound that we also need, using a theorem of Fu and Wan
\cite{FW}. In section 4 we give the proof of Theorem~\ref{thm:main} in odd
characteristic. In section 5 we give the modifications necessary to prove the
result in characteristic $2$.

Throughout the paper $G$ will denote the Galois group of $L/F$, which is a cyclic
group of order $n$ generated by the Frobenius automorphism. The letter $a$ denotes
a fixed nonzero element of $F$, and $\Fbar$ denotes an algebraic closure of $F$
containing $L$. If $f\in L(x)$, and if $\sigma\in G$, then $\sigma(f)$ denotes the
rational function with $\sigma$ applied to each coefficient of the numerator and of
the denominator of $f$.

\section{Background}

In this section we will prepare some results, all of which will be needed in the
proof of Theorem~\ref{thm:main}.

\subsection{Estimate of $\omega(m)$}

Let $\omega(m)$ be the number of distinct prime factors of $m$. We will prove an
inequality that we need later in the proof.

\begin{lemma}\label{lem:omega}
Let $c>1$ be a real constant. Then
\[
\sqrt q>c\left(2^{\omega(q^n-1)}-1\right)
\]
for all $q$ sufficiently large.
\end{lemma}

In fact, stronger statements are known to be true, so we can prove what we need
with elementary estimates.

\begin{proof}
We use a well known theorem (\cite{T} Chapter I.5, Section 5.3) which states that
\[
\omega(m)<2\,\frac{\log m}{\log\log m}
\]
for all $m$ sufficiently large (in fact \cite{T} has $1+o(1)$ instead of $2$).

Replacing $m$ with $q^n-1$, and replacing $\log(q^n-1)$ with $\log(q^n)$, and
replacing $\log\log(q^n-1)$ with $\log\log q$, we get
\[
\omega(q^n-1)<2n\,\frac{\log q}{\log\log q}.
\]
Then
\[
2^{\omega(q^n-1)}<2^{\frac{2n\log q}{\log\log q}}
=e^{\frac{2n\log q\,\log 2}{\log\log q}}=q^{\frac{2n\log 2}{\log\log q}}.
\]
The exponent $\frac{2n\log 2}{\log\log q}$ goes to $0$ as $q\to\infty$, so
$\frac{2n\log 2}{\log\log q}<1/4$ for all $q$ sufficiently large. (The choice of
$1/4$ could be any number between $0$ and $1/2$.) Therefore, for sufficiently large
$q$, we may conclude
\[
2^{\omega(q^n-1)}<q^{1/4}.
\]
Multiplying by $c$ gives $c\cdot 2^{\omega(q^n-1)}<c\,q^{1/4}$ and the simple
inequality $c\,q^{1/4}<q^{1/2}+c$ (for all $q$ sufficiently large) completes the
proof.
\end{proof}

\subsection{From a primitive element to a primitive polynomial}

\begin{lemma}\label{lem:minpoly}
Let $y\in L$ be a primitive element, and suppose that $y=u+a/u$ for some nonzero
element $u$ of an extension field of $L$ such that $u^n+a^n/u^n\in F$. Then the
minimal polynomial $f$ of $y$ over $F$ has the form $f=D_n(x,a)-b$ for some
$b\in F$.
\end{lemma}

\begin{proof}
We first show that $D_k(u+a/u,a)=u^k+a^k/u^k$ for all $k\ge0$. This is clear for
$k=0$ and $k=1$, and for $k\ge1$ we have
\[
\Bigl(u+\frac au\Bigr)\Bigl(u^k+\frac{a^k}{u^k}\Bigr)
-a\Bigl(u^{k-1}+\frac{a^{k-1}}{u^{k-1}}\Bigr)
=u^{k+1}+\frac{a^{k+1}}{u^{k+1}} ,
\]
so the claim follows by induction from the recurrence defining $D_k(x,a)$.

Put $b=u^n+a^n/u^n$, which lies in $F$ by assumption. Then $D_n(y,a)=b$, so $y$
is a root of $D_n(x,a)-b$, which is a monic polynomial of degree $n$ in $F[x]$.
Since $y$ is a primitive element of $L$ we have $F(y)=L$, so the minimal
polynomial of $y$ over $F$ has degree $n$. Therefore $f=D_n(x,a)-b$.
\end{proof}

By this Lemma, in order to prove Theorem~\ref{thm:main} we must prove the
existence of a primitive element $y$ in $L$ of the form $y=u+a/u$ with
$u^n+a^n/u^n\in F$.

\subsection{Existence and Properties of $P(x)$}

The next lemma constructs a rational function $P(x)$ with the property that $P(s)$
is an element of $L$ of the form $u+a/u$ with $u^n+a^n/u^n\in F$, for every
$s\in F$ which is not a pole of $P(x)$.

\begin{lemma}\label{lem:P}
If $n\mid q-1$, there exist $\zeta\in F^\times$ of order $n$ and
$\theta\in L^\times$ such that $\theta^q=\zeta\theta$. If $n\mid q+1$, there exist
$\zeta\in\F_{q^2}^\times$ of order $n$, an element $u_0\in\F_{q^{2n}}^\times$ and
an element $\beta\in\F_{q^2}\setminus F$ such that $u_0^{\,q+1}=\zeta a$. For any such elements put
\[
v(x)=\theta x\quad(\text{if } n\mid q-1),\qquad\qquad
v(x)=u_0\,\frac{x+\beta^q}{x+\beta}\quad(\text{if } n\mid q+1).
\]
Then the rational function
\[
P(x)=v(x)+\frac{a}{v(x)}
\]
lies in $L(x)$ and has at most one pole in $F$. For every $s\in F$ which is not a
pole of $P(x)$, the element $P(s)$ lies in $L$, and $P(s)=u+a/u$ where $u=v(s)$
satisfies $u^n+a^n/u^n\in F$. Moreover $u^{q-1}=\zeta$ if $n\mid q-1$, and
$u^{q+1}=\zeta a$ if $n\mid q+1$.
\end{lemma}

\begin{proof}
We want to first show that
there exist elements with
\begin{equation}\label{eq:data}
\theta^q=\zeta\theta\quad(\text{if } n\mid q-1),\qquad\qquad
u_0^{\,q+1}=\zeta a\quad(\text{if } n\mid q+1).
\end{equation}

Suppose first that $n\mid q-1$. Let $g$ be a generator of the cyclic group
$L^\times$ and put $M=(q^n-1)/(q-1)=1+q+\dots+q^{n-1}$. Since $q\equiv1\pmod n$
we have $M\equiv n\equiv 0\pmod n$. Put $\theta=g^{M/n}$ and
$\zeta=\theta^{q-1}=g^{(q^n-1)/n}$. Then $\zeta$ has order $n$, and $\zeta^{q-1}=1$
because $n\mid q-1$, so $\zeta\in F^\times$. This proves \eqref{eq:data} in this
case. Note that $(\theta^n)^q=\zeta^n\theta^n=\theta^n$, so $\theta^n\in F$.

In this case
\[
P(x)=\theta x+\frac{a}{\theta x}=\frac{\theta^2x^2+a}{\theta x}\in L(x),
\]
and the only pole of $P(x)$ in $F$ is $0$. Let $s\in F$ be nonzero and put
$u=v(s)=s\theta$. Then $u^{q-1}=\theta^{q-1}=\zeta$ and $P(s)=u+a/u\in L$.
Moreover $u^n=s^n\theta^n\in F$, so $u^n+a^n/u^n\in F$.

Now suppose that $n\mid q+1$. Since $n$ divides $q^2-1$, the cyclic group
$\F_{q^2}^\times$ contains an element $\zeta$ of order $n$, and $\zeta^{q+1}=1$
because $n\mid q+1$. Thus $\zeta^q=\zeta^{-1}$. The group $\F_{q^{2n}}^\times$ is
cyclic of order $q^{2n}-1$, which is divisible by $q+1$, so the image of the map
$z\mapsto z^{q+1}$ on this group consists of all $z$ with
$z^{(q^{2n}-1)/(q+1)}=1$. We have
\[
\frac{q^{2n}-1}{q+1}=(q-1)\sum_{j=0}^{n-1}q^{2j}.
\]
Now $a^{q-1}=1$, and since $\zeta^{q^2}=\zeta$ we get
$\zeta^{\sum_{j}q^{2j}}=\zeta^n=1$. Therefore
\[
(\zeta a)^{(q^{2n}-1)/(q+1)}=1,
\]
so there exists $u_0\in\F_{q^{2n}}^\times$ with $u_0^{\,q+1}=\zeta a$. Finally let
$\beta$ be any element of $\F_{q^2}$ which is not in $F$. This proves
\eqref{eq:data} in this case.

Next let $u$ be any element of $\F_{q^{2n}}$ with $u^{q+1}=\zeta a$. Then
$u^q=\zeta a/u$, and so
$u^{q^2}=\zeta^{q}a/u^q=\zeta^{-1}a\cdot u/(\zeta a)=\zeta^{-2}u$. Since $\zeta$ is
fixed by $z\mapsto z^{q^2}$, it follows by induction that for all $j\ge0$
\begin{equation*}
u^{q^{2j}}=\zeta^{-2j}u\qquad\text{and}\qquad
u^{q^{2j+1}}=\bigl(\zeta^{-2j}u\bigr)^q=\zeta^{2j+1}\,\frac au. \tag{$*$}
\end{equation*}
Because $n$ is odd and $\zeta^n=1$, the second formula gives $u^{q^n}=a/u$.
Therefore $y=u+a/u$ satisfies $y^{q^n}=a/u+u=y$, so $y\in L$. Moreover
$(u^n)^q=(\zeta a/u)^n=a^n/u^n$, so the element $u^n+a^n/u^n$ is fixed by
$z\mapsto z^q$, that is, $u^n+a^n/u^n\in F$.

In this case $P(x)=A(x)/B(x)$, where
\[
A(x)=u_0\,(x+\beta^q)^2+\frac{a}{u_0}\,(x+\beta)^2,\qquad
B(x)=(x+\beta)(x+\beta^q).
\]
We have $B(x)=x^2+(\beta+\beta^q)x+\beta^{q+1}\in F[x]$, and $B(x)$ has no roots
in $F$ because $\beta\notin F$. Thus $P(x)$ has no poles in $F$. To see that
$A(x)\in L[x]$, we apply the automorphism $z\mapsto z^{q^n}$ of $\F_{q^{2n}}$,
whose fixed field is $L$, to the coefficients of $A(x)$. It maps $u_0$ to $a/u_0$
as we have just shown, and it interchanges $\beta$ and $\beta^q$ because $n$ is
odd and $\beta^{q^2}=\beta$. Hence it maps $A(x)$ to
$\frac{a}{u_0}(x+\beta)^2+u_0(x+\beta^q)^2=A(x)$. So the coefficients of $A(x)$
lie in $L$, and $P(x)\in L(x)$.

Finally let $s\in F$ and put $w=(s+\beta^q)/(s+\beta)$. Then
$w^q=(s+\beta)/(s+\beta^q)=w^{-1}$, so $w^{q+1}=1$. Therefore $u=v(s)=u_0w$
satisfies $u^{q+1}=u_0^{\,q+1}=\zeta a$, and $P(s)=u+a/u$. By what we have shown
above, $P(s)\in L$ and $u^n+a^n/u^n\in F$.
\end{proof}

\begin{lemma}\label{lem:fibres}
Let $K$ be any field containing $F$, and let $u,u'\in K$ be nonzero.
\begin{enumerate}
\item $u+a/u=0$ if and only if $u^2=-a$.
\item If $u+a/u=u'+a/u'$, then $u'=u$ or $uu'=a$.
\end{enumerate}
\end{lemma}

\begin{proof}
The first statement is clear. For the second, multiplying
$u+a/u=u'+a/u'$ by $uu'$ gives $u^2u'+au'=uu'^2+au$, that is,
$(u-u')(uu'-a)=0$.
\end{proof}

\begin{lemma}\label{lem:roots}
Let $P(x)$ be as in Lemma~\ref{lem:P}. Let $\alpha\in\Fbar$ be a root of $P(x)$.
Assume that $\ch F\ne 2$.
\begin{enumerate}
\item $\alpha$ is a simple root of $P(x)$.
\item For every $\sigma\in G$, $\sigma\ne1$, $\alpha$ is neither a root nor a pole
of $\sigma(P)$. In particular $P$ and $\sigma(P)$ have no common roots in $\Fbar$.
\end{enumerate}
\end{lemma}

\begin{proof}
1. Recall that $P(x)=v(x)+a/v(x)$. If $x_0\in\Fbar$ is a root or a pole of
$v(x)$, then $x_0$ is a pole of $P(x)$. Otherwise $v(x_0)$ is a nonzero element of
$\Fbar$ and $P(x_0)=v(x_0)+a/v(x_0)$. So by Lemma~\ref{lem:fibres}, the roots of
$P(x)$ are the elements $x_0\in\Fbar$ with $v(x_0)^2=-a$. Let $\rho\in\Fbar$ with
$\rho^2=-a$.

If $n\mid q-1$ then $P(x)=(\theta^2x^2+a)/(\theta x)$ and
$\theta^2x^2+a=(\theta x-\rho)(\theta x+\rho)$. Since $\rho\ne-\rho$, the numerator
has two distinct roots $\pm\rho/\theta$, and neither of them is a root of the
denominator. So both roots of $P(x)$ are simple.

If $n\mid q+1$ then $P(x)=A(x)/B(x)$ as in the proof of Lemma~\ref{lem:P}, and
\[
u_0\,A(x)=u_0^{\,2}(x+\beta^q)^2-\rho^2(x+\beta)^2=\ell_+(x)\,\ell_-(x),
\]
where $\ell_\pm(x)=u_0(x+\beta^q)\pm\rho\,(x+\beta)$. The leading coefficients $u_0\pm\rho$ of $\ell_\pm(x)$ are nonzero: otherwise
$u_0^{\,2}=\rho^2=-a$, and raising this to the power $q+1$ gives
$\zeta^2a^2=a^2$, which is impossible since $\zeta$ has odd order $n\ge 3$. So
$\ell_+(x)$ and $\ell_-(x)$ have degree $1$. They have no common root, because a
common root $x$ would be a root of $\ell_+(x)-\ell_-(x)=2\rho\,(x+\beta)$ and of
$\ell_+(x)+\ell_-(x)=2u_0\,(x+\beta^q)$, which is impossible since
$\beta\ne\beta^q$. Finally $A(-\beta)=u_0(\beta^q-\beta)^2\ne0$ and
$A(-\beta^q)=(a/u_0)(\beta-\beta^q)^2\ne0$, so the roots of $A(x)$ are not roots of
$B(x)$. Therefore $P(x)$ has two distinct roots in $\Fbar$, and both are simple.

It remains to prove that $\alpha$ is neither a root nor a pole of $\sigma(P)$ for
every $\sigma\in G$ with $\sigma\ne1$.

2. Let $\sigma$ be the Frobenius automorphism on $L$, $\sigma(z)=z^q$, so that
$G=\{\sigma^i:0\le i\le n-1\}$. We claim that for $0\le i\le n-1$
\begin{equation}\label{eq:sigmaP}
\sigma^i(P)(x)=v_i(x)+\frac{a}{v_i(x)},\qquad\text{where}\quad
v_i(x)=\begin{cases}\zeta^{\,i}\,v(x)&\text{if } n\mid q-1,\\[3pt]
\zeta^{-i}\,v(x)&\text{if } n\mid q+1.\end{cases}
\end{equation}
If $n\mid q-1$ this is clear, because $v(x)=\theta x$ and
$\sigma^i(\theta)=\theta^{q^i}=\zeta^i\theta$ by \eqref{eq:data}. Suppose
$n\mid q+1$. The map $z\mapsto z^{q^i}$ is an automorphism of $\F_{q^{2n}}$ which
restricts to $\sigma^i$ on $L$, so $\sigma^i(A)$ is obtained by applying this map
to $u_0$, $\beta$ and $\beta^q$ in the formula for $A(x)$. We use the formulas
$(*)$ in the proof of Lemma~\ref{lem:P}. If $i$ is even, the map sends $u_0$ to
$\zeta^{-i}u_0$ and fixes $\beta$ and $\beta^q$, so
\[
\sigma^i(A)(x)=\zeta^{-i}u_0\,(x+\beta^q)^2+\frac{a}{\zeta^{-i}u_0}\,(x+\beta)^2 .
\]
If $i$ is odd, the map sends $u_0$ to $\zeta^{i}a/u_0$ and interchanges $\beta$
and $\beta^q$, so
\[
\sigma^i(A)(x)=\frac{\zeta^{i}a}{u_0}\,(x+\beta)^2+\frac{u_0}{\zeta^{i}}\,(x+\beta^q)^2,
\]
which is the same polynomial as before. Since $\sigma^i(B)=B$, dividing by $B(x)$
gives \eqref{eq:sigmaP}.

Since $\alpha$ is a root of $P(x)$, we have seen in the proof of part 1 that
$v(\alpha)$ is defined and nonzero, and $v(\alpha)^2=-a$. Let
$1\le i\le n-1$. The rational functions $v_i(x)$ and $v(x)$ differ by a nonzero
constant factor, so $v_i(\alpha)$ is defined and nonzero, and therefore $\alpha$
is not a pole of $\sigma^i(P)$ by \eqref{eq:sigmaP}. If $\alpha$ were a root of
$\sigma^i(P)$, then Lemma~\ref{lem:fibres} and \eqref{eq:sigmaP} would give
$v_i(\alpha)^2=-a$. But $v_i(\alpha)^2=\zeta^{\pm2i}v(\alpha)^2=-\zeta^{\pm2i}a$,
so we would get $\zeta^{2i}=1$. This is impossible since $\zeta$ has odd order $n$
and $n$ does not divide $i$.
\end{proof}

In the next lemma, and in the rest of the paper, the multiplicity of
$\alpha\in\Fbar$ as a root of a nonzero rational function $R=R_1/R_2$, where
$R_1,R_2$ are coprime polynomials, means its multiplicity as a root of $R_1$; the
poles of $R$ are the roots of $R_2$.

\begin{lemma}\label{lem:mult}
Let $R\in L(t)$ be a nonzero rational function, let $\alpha\in\Fbar$ be a root of
$R$ of multiplicity $\mu\ge1$, and suppose that $\alpha$ is neither a root nor a
pole of $\sigma(R)$ for every $\sigma\in G$ with $\sigma\ne1$. Then $\alpha$ is a
root of $\prod_{i=0}^{n-1}R(t^{q^i})$ of multiplicity exactly $\mu$. Consequently,
if $m\ge1$ does not divide $\mu$, then $\prod_{i=0}^{n-1}R(t^{q^i})$ is not of the
form $h(t)^m$ with $h\in\Fbar(t)$.
\end{lemma}

\begin{proof}
Write $R=R_1/R_2$ where $R_1,R_2\in L[t]$ are coprime, and write
$R_1=\sum_jc_jt^j$. Let $\sigma$ be the Frobenius automorphism on $L$,
$\sigma(z)=z^q$, extended to $L[t]$ coefficientwise. For $0\le i\le n-1$ the map
$x\mapsto x^{q^i}$ is a ring endomorphism of $L[t]$, and
$\sigma^{-i}(c)^{q^i}=\sigma^i(\sigma^{-i}(c))=c$ for $c\in L$. Hence
\[
\bigl(\sigma^{-i}(R_1)(t)\bigr)^{q^i}
=\Bigl(\sum_j\sigma^{-i}(c_j)\,t^j\Bigr)^{q^i}
=\sum_j\sigma^{-i}(c_j)^{q^i}\,t^{jq^i}
=\sum_jc_j\,t^{jq^i}=R_1(t^{q^i}),
\]
and in the same way $\bigl(\sigma^{-i}(R_2)(t)\bigr)^{q^i}=R_2(t^{q^i})$. Therefore
$R(t^{q^i})=\bigl(\sigma^{-i}(R)(t)\bigr)^{q^i}$, so $\alpha$ is a root (or a pole)
of $R(t^{q^i})$ if and only if it is a root (or a pole) of $\sigma^{-i}(R)$, and
the multiplicity of $\alpha$ as a root of $R(t^{q^i})$ is $q^i$ times its
multiplicity as a root of $\sigma^{-i}(R)$. For $i=0$ this multiplicity is $\mu$.
For $i=1,\dots,n-1$ we have $\sigma^{-i}\ne1$, so $\alpha$ is neither a root nor a
pole of $\sigma^{-i}(R)$ by hypothesis, and hence neither a root nor a pole of
$R(t^{q^i})$. Multiplying, $\alpha$ is a root of $\prod_{i=0}^{n-1}R(t^{q^i})$ of
multiplicity exactly $\mu$.

Suppose $\prod_{i=0}^{n-1}R(t^{q^i})=h^m$ with $h=h_1/h_2$, where
$h_1,h_2\in\Fbar[t]$ are coprime. Then $\alpha$ is a root of $h_1$ and not of
$h_2$, and the multiplicity of $\alpha$ in $\prod_iR(t^{q^i})$ is $m$ times its
multiplicity in $h_1$. Hence $m\mid\mu$.
\end{proof}

\section{Proof of Character Sum Bound}

The proof of \eqref{eq:charsum} uses the following generalization of a theorem of
Weil. This is Theorem 5.5 in \cite{FW}.

\begin{theorem}[Fu-Wan \cite{FW}]\label{thm:FW}
Let $f(t)\in\F_{q^d}(t)$ be a rational function. Write
$f(t)=\prod_{j=1}^kf_j(t)^{n_j}$, where $f_j(t)\in\F_{q^d}[t]$ are irreducible
polynomials and $n_j$ are non-zero integers. Let
$\chi:\F_{q^d}^*\to\Qlbar^{*}$ be a multiplicative character for $\F_{q^d}$.
Suppose that the rational function $\prod_{i=0}^{d-1}f(t^{q^i})$ is not of the
form $h(t)^{\ord(\chi)}$ in $\overline{\F}(t)$, where $\ord(\chi)$ is the smallest
positive integer $m$ such that $\chi^m=1$. Then we have
\[
\Biggl|\ \sum_{\substack{s\in\F_q\\ f(s)\ne0,\infty}}\chi\bigl(f(s)\bigr)\Biggr|
\ \le\ \Biggl(d\sum_{j=1}^k\deg(f_j)-1\Biggr)\sqrt q .
\]
\end{theorem}

The characters take values in $\Qlbar^{\times}$. Since character values are roots
of unity, we can replace $\Qlbar^{\times}$ with $\C^\times$ via a fixed field
isomorphism $\Qlbar\cong\C$.

Finally then, we have the character sum bound that we need:

\begin{corollary}\label{cor:charsum}
Let $P(x)$ be as in Lemma~\ref{lem:P}. Let $\chi\ne\chi_0$ be a multiplicative
character of $L$, and assume that $\ch F\ne 2$. Then
\[
\Biggl|\ \sum_{\substack{s\in F\\ P(s)\ne0,\infty}}\chi\bigl(P(s)\bigr)\Biggr|
\ \le\ (4n-1)\sqrt q .
\]
\end{corollary}

\begin{proof}
We apply Theorem~\ref{thm:FW} with $d=n$, $\F_{q^d}=L$ and $f=P$. Let
$m=\ord\chi\ge2$.

First we note that the function $s\mapsto P(s)$, defined on the elements $s\in F$
which are not poles of $P(x)$, is injective, and that $P(x)$ has no roots in $F$.
To see this, recall from Lemma~\ref{lem:P} that $P(s)=u+a/u$ where $u=v(s)$
satisfies $u^{q-1}=\zeta$ (if $n\mid q-1$) or $u^{q+1}=\zeta a$ (if $n\mid q+1$).
If $P(s)=0$ then $u^2=-a$ by Lemma~\ref{lem:fibres}. If $P(s)=P(s')$ with
$s\ne s'$, and $u'=v(s')$, then $u'\ne u$ (because $v(x)$ is a fractional linear
transformation, which is injective), and so $uu'=a$ by Lemma~\ref{lem:fibres}. In the case $n\mid q-1$, raising either of the equations
$u^2=-a$, $uu'=a$ to the power $q-1$ gives $\zeta^2=1$. In the case $n\mid q+1$,
raising either of them to the power $q+1$ gives $\zeta^2a^2=a^2$. Both are
impossible because $\zeta$ has odd order $n\ge3$.

Let $\alpha\in\Fbar$ be a root of $P$ and let $\mu$ be its multiplicity. Since
$\ch F\ne2$, $\mu=1$ by Lemma~\ref{lem:roots}(1), and therefore $m\ge2$ does not
divide $\mu$. By Lemma~\ref{lem:roots}(2), $\alpha$ is neither a root nor a pole of
$\sigma(P)$ for all $\sigma\ne1$, so Lemma~\ref{lem:mult} implies that
$\prod_{i=0}^{n-1}P(t^{q^i})$ is not of the form $h(t)^m$ with $h\in\Fbar(t)$.

Let $P=\prod_{j=1}^kR_j^{n_j}$ be the factorization of $P$ into pairwise
non-associate irreducible polynomials $R_j\in L[t]$, with nonzero integers $n_j$.
(The irreducible factors of the denominator of $P$ occur with exponent $-1$, so a
nonzero constant can be absorbed into one of them.) The $R_j$ with $n_j>0$ divide
the numerator of $P$ and the $R_j$ with $n_j<0$ divide the denominator of $P$, and
both of these have degree at most $2$. Then $\sum_j\deg R_j\le 4$, so
$d\sum_j\deg R_j-1\le 4n-1$, and so the result follows from
Theorem~\ref{thm:FW}.
\end{proof}

\section{Proof of Theorem}

Here we present the proof of Theorem~\ref{thm:main}. This proof will work for odd
characteristic. In the next section we show how to modify the proof for
characteristic $2$.

Let $y\in\F_{q^n}$. Define the indicator function of primitive elements by
\[
\ind(y)=\begin{cases}1&\text{if $y$ is a primitive element,}\\
0&\text{otherwise.}\end{cases}
\]

From a result of Vinogradov (see exercise 5.14 in \cite{LN}) we have
\[
\ind(y)=\frac{\varphi(q^n-1)}{q^n-1}\sum_{d\mid(q^n-1)}\frac{\mu(d)}{\varphi(d)}
\sum_{\chi:\,\ord(\chi)=d}\chi(y)
\]
where $\mu$ is the M\"obius function, $\varphi$ is Euler's totient function, and
$\chi$ is a multiplicative character of $\F_{q^n}^*$ (we use the convention
$\chi(0)=0$).

For any subset $S$ of $L=\F_{q^n}$ it is clear that
\[
\sum_{y\in S}\ind(y)=\text{number of primitive elements in } S.
\]
By an abuse of notation we define
\[
S(\chi)=\sum_{y\in S}\chi(y).
\]
Then
\begin{equation}\label{eq:NS}
N_S:=\text{number of primitive elements in } S
=\frac{\varphi(q^n-1)}{q^n-1}\sum_{d\mid(q^n-1)}\frac{\mu(d)}{\varphi(d)}
\sum_{\chi:\,\ord(\chi)=d}S(\chi).
\end{equation}

In Section 2 we constructed a rational function $P\in L(t)$ with the property
that $P(s)$ is an element of $L$ of the form $u+a/u$ with $u^n+a^n/u^n\in F$, for
all $s\in F$ which are not poles of $P$. We define
\[
S=\{P(s): s\in F,\ P(s)\ne\infty\}.
\]
If we prove that $N_S>0$ for this $S$, then Theorem~\ref{thm:main} follows by
Lemma~\ref{lem:minpoly}.

In the expression \eqref{eq:NS} for $N_S$ we separate out the term with $d=1$
from the other terms. The $d=1$ term is equal to $|S|$, using the fact that $P(x)$
has no roots in $F$, and $|S|\ge q-1$ because the function $s\mapsto P(s)$ is
injective and $P(x)$ has at most one pole in $F$ (see Lemma~\ref{lem:P} and the
proof of Corollary~\ref{cor:charsum}). We may write
\[
N_S=\frac{\varphi(q^n-1)}{q^n-1}\Bigl(|S|+E_S\Bigr)
\]
where
\begin{equation}\label{eq:ES}
E_S=\sum_{d\mid(q^n-1),\,d>1}\frac{\mu(d)}{\varphi(d)}
\sum_{\chi:\,\ord(\chi)=d}S(\chi).
\end{equation}

To prove that $N_S>0$ it suffices to prove that $|E_S|<q-1$.

Taking absolute values in \eqref{eq:ES} and using the triangle inequality gives
\begin{equation}\label{eq:triangle}
|E_S|\ \le\sum_{d\mid(q^n-1),\,d>1}\frac{|\mu(d)|}{\varphi(d)}
\sum_{\chi:\,\ord(\chi)=d}|S(\chi)|.
\end{equation}

Since the function $s\mapsto P(s)$ is injective and $P(x)$ has no roots in $F$,
we have $S(\chi)=\sum_{s\in F,\,P(s)\ne0,\infty}\chi(P(s))$. So we proved in
Corollary~\ref{cor:charsum} that (for $\ch F\ne2$)
\begin{equation}\label{eq:charsum}
|S(\chi)|\le(4n-1)\sqrt q .
\end{equation}

Applying this character sum bound \eqref{eq:charsum} to \eqref{eq:triangle} gives
\[
|E_S|\ \le\sum_{d\mid(q^n-1),\,d>1}\frac{|\mu(d)|}{\varphi(d)}
\sum_{\chi:\,\ord(\chi)=d}(4n-1)\sqrt q .
\]
Since there are exactly $\varphi(d)$ characters of order $d$, we get
\[
|E_S|\ \le\sum_{d\mid(q^n-1),\,d>1}|\mu(d)|\,(4n-1)\sqrt q .
\]

The terms with $\mu(d)=0$ can obviously be ignored --- they are the non-squarefree
divisors. So we restrict ourselves to squarefree divisors. We then have
\begin{equation}\label{eq:squarefree}
|E_S|\ \le\sum_{\substack{d\mid(q^n-1)\\ \mu(d)\ne0,\,d>1}}(4n-1)\sqrt q .
\end{equation}

Let $\omega(m)$ be the number of distinct prime factors of $m$. This is a standard
notation for a well known function in number theory. The number of squarefree
divisors of $m$ is $2^{\omega(m)}$. Putting $m=q^n-1$, the total number of
square-free divisors of $q^n-1$ is $2^{\omega(q^n-1)}$. Subtracting the $d=1$
case, there are $2^{\omega(q^n-1)}-1$ divisors $d>1$ of $q^n-1$ with
$\mu(d)\ne0$. This is the number of terms in the sum \eqref{eq:squarefree}. So we
have
\[
|E_S|\ \le\ \left(2^{\omega(q^n-1)}-1\right)(4n-1)\sqrt q .
\]

For $N_S$ to be strictly positive, it suffices that $q-1>|E_S|$, so we are done
if
\[
q-1>\left(2^{\omega(q^n-1)}-1\right)(4n-1)\sqrt q .
\]
Since $\left(2^{\omega(q^n-1)}-1\right)\sqrt q\ge1$, this inequality holds
whenever
\[
q>\left(2^{\omega(q^n-1)}-1\right)4n\sqrt q .
\]
Therefore we have proved that
\[
N_S>0\quad\text{whenever}\quad \sqrt q>4n\left(2^{\omega(q^n-1)}-1\right).
\]
This last inequality is true for all $q$ sufficiently large, by
Lemma~\ref{lem:omega} with $c=4n$. Therefore $N_S>0$ for all $q$ sufficiently
large.

\section{Modification for Characteristic 2}

Assume that $q$ is a power of $2$. We will show how to modify the proof. The
first problem is that Lemma~\ref{lem:roots}(1) fails, because $P(x)$ now has a
repeated root. Indeed, let $\rho\in F$ be the square root of $a$, so that
$\rho^2=a=-a$. If $n\mid q-1$ then $\theta^2x^2+a=(\theta x+\rho)^2$, and if
$n\mid q+1$ then $u_0A(x)=\bigl(u_0(x+\beta^q)+\rho(x+\beta)\bigr)^2$, where the
polynomial $u_0(x+\beta^q)+\rho(x+\beta)$ has degree $1$ as in the proof of
Lemma~\ref{lem:roots}. Its root is not a root of $B(x)$, because
$A(-\beta)$ and $A(-\beta^q)$ are nonzero. So in both cases $P(x)$ has exactly one
root $\alpha$ in $\Fbar$, and it has multiplicity $2$. Identity \eqref{eq:sigmaP}
still holds, and the proof of Lemma~\ref{lem:roots}(2) did not use the assumption
on the characteristic (and neither did the description of the roots of $P(x)$ at
the start of the proof of Lemma~\ref{lem:roots}), so $\alpha$ is neither a root nor
a pole of $\sigma(P)$ for $\sigma\ne1$.

By Lemma~\ref{lem:mult}, $\alpha$ has multiplicity exactly $2$ in
$\prod_iP(t^{q^i})$. So Theorem~\ref{thm:FW} applies to every $\chi$ of order at
least $3$, giving $|S(\chi)|\le(4n-1)\sqrt q$ as before. (The first part of the
proof of Corollary~\ref{cor:charsum}, showing that $s\mapsto P(s)$ is injective
and that $P(x)$ has no roots in $F$, is valid in every characteristic.)

For a quadratic character we would need a different argument. However, in
characteristic $2$ there is no quadratic character: the group $L^\times$ has odd
order $q^n-1$, so every multiplicative character $\chi\ne\chi_0$ of $L$ has odd
order, and hence order at least $3$. So the bound \eqref{eq:charsum} holds for
every $\chi\ne\chi_0$, and the proof in Section 4 goes through without any other
change.

\section{AI Declaration}

We were assisted by Claude with Lemmata 2.3, 2.4 and 2.5.

\end{document}